\documentclass{alggeom}
\newenvironment{Declaration_of_AI_use}
                {\Lsection*{Declaration of AI use}}
                {}

\usepackage[T1]{fontenc}
\usepackage{lmodern}
\usepackage{microtype}
\usepackage{amsmath}
\usepackage{amssymb}
\usepackage{amsthm}
\usepackage{thmtools}
\usepackage{mathtools}
\usepackage{mathrsfs}
\usepackage{enumitem}
\usepackage{booktabs}
\usepackage{tikz-cd}
\usepackage{dynkin-diagrams}
\usetikzlibrary{calc}
\usepackage[colorlinks=true,
            linkcolor=blue,
            citecolor=blue,
            urlcolor=blue,
            unicode=true,
            psdextra]{hyperref}
\usepackage[capitalise,noabbrev]{cleveref}
\usepackage[dvipsnames]{xcolor}

\theoremstyle{plain}
\newtheorem{theorem}{Theorem}[section]

\newtheorem{lemma}[theorem]{Lemma}
\newtheorem{corollary}[theorem]{Corollary}

\theoremstyle{definition}

\newtheorem{conjecture}[theorem]{conjecture}

\theoremstyle{remark}

\newcommand{\A}{\mathbb{A}}
\newcommand{\Pp}{\mathbb{P}}

\newcommand{\C}{\mathbb{C}}

\newcommand{\N}{\mathbb{N}}
\newcommand{\OO}{\mathcal{O}}
\newcommand{\cM}{\mathcal{M}}

\newcommand{\Spec}{\operatorname{Spec}}

\newcommand{\Hh}{\operatorname{H}}
\newcommand{\h}{\operatorname{h}}

\newcommand{\val}{\operatorname{val}}
\newcommand{\der}{\operatorname{d}}
\newcommand{\Der}{\operatorname{D}^\mathbf{b}}
\newcommand{\ev}{\operatorname{ev}}
\newcommand{\Ev}{\operatorname{Ev}}
\newcommand{\tA}{\operatorname{A}}
\newcommand{\Log}{\operatorname{Log}}
\newcommand{\Van}{\operatorname{V}}

\newcommand{\coker}{\operatorname{coker}}
\newcommand{\Coh}{\operatorname{Coh}}

\newcommand{\brian}[1]{{\color{blue} \sf $\clubsuit\clubsuit\clubsuit$ Brian: [#1]}}
\renewcommand{\brian}[1]{}

\newcommand{\STHan}[1]{{\color{ForestGreen} \sf $\diamondsuit\diamondsuit\diamondsuit$ Shuting: [#1]}}
\renewcommand{\STHan}[1]{}

\DeclarePairedDelimiter{\abs}{\lvert}{\rvert}
\DeclarePairedDelimiter{\norm}{\lVert}{\rVert}

\begin{document}

\title[Analytically Dense Entire Curves on Classically \(\A^1\)-Connected Varieties]{Analytically Dense Entire Curves on Classically \(\A^1\)-Connected Varieties}

\author{Shuting Han}
\email{hanshu@bc.edu}
\address{Department of Mathematics\\
Boston College\\
Boston, MA, 02467\\
United States}




\begin{abstract}
Let $\underline{X}^\circ$ be a quasi-projective smooth variety over $\C$. We prove that if $\underline{X}^\circ$ is classically $\A^1$-connected, then there exists an analytically dense entire curve $h: \C \xrightarrow{} \underline{X}^\circ$. This gives a logarithmic counterpart of the existence theorem for dense entire curves on rationally connected projective smooth varieties in \cite{be7e579ff4b741e1af0f04cb0b13e272}.

Compactify $\underline{X}^\circ$ with a strict normal crossing pair $(\underline{X}, \underline{D})$. We show that by modifying $\underline{X}$ birationally, we can always assume that there is a sufficiently free $\A^1$-curve intersecting a codimension one stratum of the boundary, which is the ideal situation to apply logarithmic techniques in \cite{CLT26}. And we inductively construct a converging sequence of $\A^1$-curves passing through an increasing finite subset of a countable analytically dense set and obtain a dense entire curve as its analytical limit. The results of this article strengthen the relation between theories of $\A^1$-curves on non-proper varieties and rational curves on proper varieties.
\end{abstract}

\maketitle

\section{Introduction}
\label{sec:introduction}


For a smooth variety over $\C$, the distribution of \emph{entire curves} on the variety is expected to reflect its birational geometry. On the hyperbolic side, the Green--Griffiths--Lang conjecture\footnote{See e.g. \cite{demailly2015greengriffithslangconjecture}} predicts that when $(\underline{X}, \underline{D})$ is a strict normal crossing pair of general type, its interior $\underline{X}^\circ := \underline{X} \setminus \underline{D}$ admits no Zariski-dense entire curve. For \emph{special varieties} which is introduced by \cite{AIF_2004__54_3_499_0} as the opposite to varieties for general type, Campana's conjecture\footnote{See e.g. \cite[Conjecture 4.2]{CW23}.} predicts that a compact K\"ahler manifold is special if and only if it admits a Zariski-dense or analytically dense curve. As a supporting evidence, \cite{CW23} proved that a rationally connected projective smooth variety, which is considered as the simplest case of special varieties, admits an analytically dense entire curve. Moreover, the existence of dense entire curves has seen a lot of attention recently due to progress in the theory of Oka and Oka-1 manifolds.

In this paper, we mainly focus on quasi-projective smooth varieties. By \cite{Campana_2011, LuWinkelmann+2012+399+418, https://doi.org/10.1112/plms.70108}, one can define specialness for quasi-projective smooth varieties via replacing (co)tangent bundles with log (co)tangent bundles. Meanwhile, a series of previous works on \emph{$\A^1$-curves} including \cite{CZ19, Chen_2014, Chen_2015} suggested a strong analogy between $\A^1$-curves on quasi-projective varieties and rational curves on projective varieties. Thus it is reasonable to phrase a partial extension of Campana's  conjecture for quasi-projective smooth varieties as follows:

\begin{conjecture}[(Campana's conjecture for Quasi-Projective Smooth Varieties)]
\label{conj:Campana}
A quasi-projective smooth variety $\underline{X}^\circ$ is special in the sense of \cite[Definition 1.2]{LuWinkelmann+2012+399+418} if and only if one of the following holds:
\begin{enumerate}[label=\textup{(\roman*)}]
\item There is a Zariski-dense entire curve $h: \C \to \underline{X}^\circ$;
\item There is an analytically dense entire curve $h: \C \to \underline{X}^\circ$;
\item The variety $\underline{X}^\circ$ is geometrically-special in the sense of \cite[Definition 1.7]{https://doi.org/10.1112/plms.70108}. \brian{As we discussed, this conjecture does not look quite right.  Also, you should read the literature carefully to see if such a statement exists in the literature -- I am confident that it does.}
\end{enumerate}
\end{conjecture}

Once we state the definition of \emph{classically $\A^1$-connectedness}, it would be obvious that $\underline{X}^\circ$ satisfies (iii) if it is classically $\A^1$-connected. Hence $\A^1$-connected varieties can be considered as the simplest quasi-projective special varieties. As a generalization of \cite{CW23} and a partial answer of \cref{conj:Campana}, we prove that every classically $\A^1$-connected quasi-projective smooth variety admits an analytically dense entire curve. 

Assuming the equivalence between (i) and (ii), the special case of surfaces was proved previously by Buzzard and Lu -- it can be directly deduced from \cite{BuzzardLu2000, BuzzardLu2000_AJM, Miyanishi2001OpenSurfaces}. Let $\overline{\kappa}(\underline{X}^\circ)$ be the log-Kodaira dimension. We will see in \cref{sec:construction} that there is a very free $\A^1$-curve or rational curve on $\underline{X}^\circ$, hence $\overline{\kappa}(\underline{X}^\circ) = - \infty$. After running the log minimal model program\footnote{See \cite{kollar1998birational}}, we reduce to the cases that either $\underline{X}^\circ$ is \emph{log ruled}, i.e. $\A^1 \times \underline{T} \subset \underline{X}^\circ$ as a open subvariety where $\underline{T}$ is a smooth curve, or $\underline{X}^\circ \xrightarrow{\sim} (\A^2 \setminus \{0\})/G$ where $G$ is a finite subgroup of $\operatorname{GL}_2(\C)$ by \cite{Miyanishi2001OpenSurfaces}. For the first case, \cite[Theorem 5.7]{BuzzardLu2000} or \cite[Theorem 1.7]{BuzzardLu2000_AJM} confirmed the existence of a Zariski-dense entire curve. For the second case, we can construct a Zariski-dense or analytically dense entire curve by decsanding such a curve on $\A^2 \setminus \{ 0 \}$. 

Now let us lay down the definition of classical $\A^1$-connectedness. Suppose $\underline{U}$ is an integral variety over $\C$. A \emph{classical $\A^1$-curve} on $\underline{U}$ is a non-constant proper morphism $\underline{f}: \A^1 \xrightarrow{} \underline{U}$ and a \emph{family of classical $\A^1$-curves} of $\underline{U}$ is a morphism $\underline{f}: \A^1 \times \underline{T} \xrightarrow{} \underline{U}$ so that $\underline{f} |_{\overline{t}}$ is a classical $\A^1$-curve for every geometric point $\overline{t} \in \underline{T}$. We say $U$ is \emph{classically $\A^1$-connected}\footnote{This concept might be simply called \emph{$\A^1$-connected} in other literature. However, we choose this term to avoid the existing terms in $\A^1$-homotopy theory and logarithmic geometry.} if there exist a family of classical $\A^1$-curves $\underline{f}: \A^1 \times \underline{T} \xrightarrow{} \underline{U}$, so that the induced morphism $\underline{f}^{(2)}: \A^1 \times \A^1 \times \underline{T} \xrightarrow{} \underline{U}$ is dominant, i.e. $\underline{f}$ is \emph{doubly dominant}.

\begin{restatable}[(Main Result)]{theorem}{mainthm}
\label{thm:main}
Let $\underline{X}^\circ$ be a classically $\A^1$-connected quasi-projective smooth variety. There exists an analytically dense entire curve $h: \C \xrightarrow{} \underline{X}^\circ$ .
\end{restatable}

In fact, the proof of \cref{thm:main} will show a slightly stronger result in the sense that the entire curve can go through any prescribed set consisting of finitely many general points. The idea of our proof is heavily inspired by \cite{CW23}, i.e. the case of rationally connected projective smooth variety, though there are significant differences in concepts and techniques involved. 

Suppose $(\underline{X}, \underline{D})$ is a compactification of $\underline{X}^\circ$. One might hope that by regarding classical $\A^1$-curves on $\underline{X}^\circ$ as rational curves on $\underline{X}$, we can repeat the process of gluing classical $\A^1$-curves and smoothing the resulting comb to produce a converging sequence of classical $\A^1$-curves as in \cite[Section 5]{CW23}. Unfortunately, such a naive analogy will not work. The essential problem is that when a classical $\A^1$-curve, considered as a rational curve on $\underline{X}$, is deforming, its image might not always be contained in $\underline{X}^\circ$. Though \cite[Theorem 5.2]{CW23} also suggested that a prescribed codimension two closed subset on $\underline{X}$ can be avoided with respect to any metric, the same method cannot be applied to the codimension one boundary $\underline{D}$ since a classical $\A^1$-curve should be allowed to be arbitrarily close to $\underline{D}$ when $\underline{X}$ is equipped with the natural K\"ahler metric.

To gain a finer control of how a rational curve intersecting $\underline{D}$ while it is deforming, we choose to work with the logarithmic generalization of classical $\A^1$-curves, namely \emph{$\A^1$-curves}. After modifying $(\underline{X}, \underline{D})$ by toroidal blow-ups, we can apply a gluing technique in \cite{CLT26} to $\A^1$-curves and smooth the resulting $\A^1$-comb under certain freeness conditions. The deformation theory of stable log maps ensures that this $\A^1$-comb always intersects $\underline{D}$ at exactly one point in the smoothing process. Hence we can obtain a sequence of $\A^1$-curves by the same framework as in \cite[Section 5]{CW23}. The convergence conditions will be almost automatically satisfied, since a one-parameter smoothing of a pre-stable curve is naturally endowed with a global coordinate system in analytic sense. This point was also alluded in \cite{CW23}, and our proof will make it more transparent.

\paragraph{Organization}
In \cref{sec:preliminaries} we introduce all the necessary
background, especially the concept of $\A^1$-curves and their deformation theory. In \cref{sec:A^1_curves} we prove several theorems about $\A^1$-curves for technical reasons. In \cref{sec:construction} we prove \cref{thm:main}.

\paragraph{Notations}
Throughout the paper, we work over the field $\C$ of complex numbers. The notation $\underline{X}^\circ$ is fixed to be the classically $\A^1$-connected quasi-projective variety that we would like to study, and $\underline{X}$ is always a compactification of $\underline{X}^\circ$ with a strict normal crossing boundary $\underline{D}$. Such compactifications exist by Hironaka's resolution of singularities, see e.g \cite{25b8a6d6-6c6b-3c21-8e38-e149b8c2b06d}. 

For a log scheme $W$, we denote its underlying scheme by $\underline{W}$. We call $W$ a \emph{geometric log point} (resp. a \emph{trivial log point}) when $\underline{W} = \Spec \overline{k}$ (resp. $(\underline{W}, \cM_W) = (\Spec \overline{k}, \overline{k}^\times)$) for some algebraically closed field $\overline{k}$. The trivial log point $(\Spec \C, \C^\times)$ is denoted as $\C_{triv}$. When $\cM_W$ is fine and saturated, we denote the open locus where $\cM_W$ is trivial by $W^\circ$.

For a log morphism $f: V \xrightarrow{} W$, we denote its underlying morphism by $\underline{f}$. When $f$ is log smooth, we use $\Omega_{V/W}$ for the log cotangent sheaf and denote $\Omega_{V/W}^\vee$ by $T_{V/W}$. When $W$ is the trivial log point, we say $V$ is log smooth if $f$ is log smooth, and write $\Omega_V$ (resp. $T_V$) for $\Omega_{V/W}$ (resp. $T_{V/W}$).

For a closed embedding $\underline{\iota}: \underline{Z} \xrightarrow{} \underline{W}$ of schemes, the log structure associated to the pair $(\underline{W}, \underline{Z})$ is the inclusion of monoids $\underline{\iota}_* \OO_{\underline{W} \setminus \underline{Z}}^\times \cap \OO_{\underline{W}} \subset \OO_{\underline{W}}$.

A log stack $\mathfrak{L}$ is an algebraic stack with fine and saturated log structure. We use $\Log_{\mathfrak{L}}$ for Olsson's log stack associated to $\mathfrak{L}$ constructed in \cite{OLSSON2003747}. Any log structure appearing in the paper will be fine and saturated. A neighborhood always means an \'etale neighborhood. For a projective variety $\underline{W}$, its Chow ring, graded by dimension, is denoted by $\tA_\bullet(\underline{W})$. For the explicit definitions of the terminologies above and other unstated conventions, please refer to \cite{doi:10.1142/S0129167X0000012X, ACGHS+13, Ogus_2018, 10.1093/acprof:oso/9780199296866.001.0001, vakil2025risingsea}.

\section{Preliminaries}
\label{sec:preliminaries}
In this section, we first review the some concepts and theorems in logarithmic geometry which will serve as the foundation of our framework, then briefly recall the resolution of $A_n$ surface singularities for future use.

\subsection{Logarithmic geometry}
Let $X$ be the log scheme associated with the pair $(\underline{X}, \underline{D} := \cup_{i = 1}^r \underline{D}_i)$. The log structute $\cM_X$ is a Deligne-Faltings log structure as proved in \cite{AC14}.
Explicitly, let $s_i \in \Hh^0(\OO_{\underline{X}}(\underline{D}_i))$ be the canonical section so that $\underline{D}_i = \Van(s_i)$. Considering $s_i$ as an element in $\Gamma(\underline{X}, \cM_X)$, we have constructed a global presentation $\delta$ for $\overline{\cM}_X$:
\[
\begin{tikzcd}
\delta: \oplus_{i = 1}^r \N \cdot \log D_i \arrow[rrr, "\log D_i \longmapsto s_i"]
&&&\cM_X \arrow[r]
&\overline{\cM}_X
\end{tikzcd}
\]
It is easy to check that the map locally lifts to a chart of $\cM_X$ by construction. By \cite{ACGHS+13} a smooth variety with a strict normal crossing boundary is log smooth. In particular, $\Omega_X$ (resp. $T_X$) is a vector bundle of rank $\dim X$.

Let $D_i$ be the log scheme associated to pair $(\underline{D}_i, \cup_{j \neq i} \underline{D}_j |_{\underline{D}_i})$. Notice that $D_i$ is log smooth and $\underline{D}_i \subset \underline{X}$ is naturally lifted to a log morphism.  Although we would not use the log structure on $D_i$ in any essential way, it is still worth to be stated for consistency.

\paragraph{Log curve}
Let $\pi: C \xrightarrow{} S$ be a log morphism and $\underline{\Sigma}  := (\underline{\sigma}_1, \dots, \underline{\sigma}_{n})$ be a tuple of sections of $\underline{\pi}$. Following \cite{GS13, Che14, CLT26}, we call the data $(\pi: C \xrightarrow{} S; \underline{\Sigma})$ a \emph{log curve} over $S$ if:
\begin{enumerate}[label=\textup{(\roman*)}]
\item The underlying data $(\underline{\pi}: \underline{C} \xrightarrow{} \underline{S}; \underline{\Sigma})$ is a pre-stable curve over $\underline{S}$ with markings $\underline{\Sigma}$;
\item The log morphism $\pi$ is proper, log smooth and integral;
\item Denote the smooth locus of $\underline{\pi}$ by $\underline{C}_{sm}$, then $\overline{\cM}_{C} |_{\underline{C}_{sm}} \xrightarrow{\sim} \underline{\pi}^{-1} \overline{\cM}_S \oplus (\oplus_{k = 1}^{n} (\underline{\sigma}_{k,*} \N))$.
\end{enumerate}
A log curve $(C/S; \underline{\Sigma})$ is called \emph{non-degenerate} if $\cM_{S, \overline{s}}$ is trivial for every geometric point $\overline{s} \in \underline{S}$. For a pre-stable curve $(\underline{C}/\underline{S}; \underline{\Sigma})$, \cite{doi:10.1142/S0129167X0000012X, GS13} defined the its \emph{basic log curve} $(C^{\sharp, \underline{\Sigma}}/S^\sharp; \underline{\Sigma})$ with the universal property that every log curve $(C/S; \underline{\Sigma})$ admitting the same underlying pre-stable curve is uniquely determined by a log morphism $S \to S^\sharp$ in the sense $C \xrightarrow{\sim} C^{\sharp, \underline{\Sigma}} \times_{S^\sharp} S$.

\paragraph{Stable log map}
A log morphism $f: C \xrightarrow{} X$ is called a \emph{log map} over $S$ if $C/S$ is a log curve. We say $f$ is \emph{stable} if $\underline{f}$ is stable in the classical sense, and $f$ is \emph{non-degenerate} if $(C/S; \underline{\Sigma})$ is non-degenerate. Let $(f: C/S \xrightarrow{} X; \underline{\Sigma})$ be a log map. Its \emph{normal complex} $N_f \in \Der(\underline{C})$ is defined by the distinguished triangle:
\[
\begin{tikzcd}
T_{C/S} \arrow[r]
& f^* T_X \arrow[r]
& N_f \arrow[r, "+1"]
& {}
\end{tikzcd}
\]  
Suppose $\underline{\sigma}_k \in \underline{\Sigma}$ is the $k^{th}$ marking. As defined in \cite{Che14, AC14}, fixing the global presentation $\delta: \N^r \xrightarrow{} \overline{\cM}_X$, the \emph{contact order} along the $k^{th}$ marking $\underline{\sigma}_k$ is the element $\mathbf{c}^k := (c^k_1, \dots, c^k_r) \in \N^r$ making the following diagram commute:
\[
\begin{tikzcd}
\underline{\sigma}_k^{-1}(f^{-1} \overline{\cM}_X) \arrow[rr, "\underline{\sigma}_k^{-1}(\overline{f^\flat})"]
&& \underline{\sigma}_k^{-1}(\overline{\cM}_C) \arrow[r, "\sim"]
& \overline{\cM}_S \oplus \N \arrow[dd] \\
&&& \\
\oplus_{i = 1}^r \N \cdot \log D_i \arrow[uu, "\underline{\sigma}_k^{-1}(\delta)"] \arrow[rrr, "\log D_i \longmapsto c_i^k \cdot \log \underline{\sigma}_k"]
&&& \N \cdot \log \underline{\sigma}_k
\end{tikzcd}
\] 
We say $\underline{\sigma}_k$ is a \emph{contact} (resp. \emph{non-contact}) \emph{marking} if $\mathbf{c}^k \neq 0$ (resp. $\mathbf{c}^k = 0$). For simplicity, we denote $\mathbf{c}^{\underline{\Sigma}}$ to be $(\mathbf{c}^1, \dots, \mathbf{c}^{|\underline{\Sigma} |}) \in (\N^r)^{|\underline{\Sigma}|}$, and $(\overline{f}: \overline{C}/S \xrightarrow{} X; \underline{\Sigma})$ to be the log map obtained by removing all non-contact markings from $(f: C/S \xrightarrow{} X; \underline{\Sigma})$. The contact order $\mathbf{c}^{\underline{\Sigma}}$ is a deformation invariant. For a non-degenerate stable log map $(f: C/\C_{triv} \xrightarrow{} X; \mathbf{p})$, notice that $\cM_C |_{\underline{C}_{sm}}$ is trivial  so that $\underline{f}(\underline{C}) \not\subset \underline{D}$, and log smoothness implies $\underline{C}$ has to be smooth. Denoting the $k^{th}$ marking by $p_k \in \mathbf{p}$. We have that $\mathbf{c}^{k} = (\val_{p_k} \underline{f}^* s_1, \dots, \val_{p_k} \underline{f}^* s_r)$ with the previously stated $s_i \in \Hh^0(\underline{X}, \OO_{\underline{X}}(\underline{D}_i))$. In particular, when $|\mathbf{p}| = 1$ we simply have $\mathbf{c}^{\mathbf{p}} = (\underline{D}_1 \cdot \underline{f}, \dots, \underline{D}_r \cdot \underline{f})$, which is a special case of the \emph{total contact order} defined in \cite{CZ19}.

\paragraph{Moduli}
Fix a triple of data $(g, \varsigma, \beta) \in \N \times (\N^r)^{\abs{\varsigma}} \times \tA_1(\underline{X})$. Let $\mathscr{M}_{g, \varsigma}(X, \beta)$ be the log stack parameterizing log stable maps satisfying $(g, \varsigma, \beta)$ constructed in \cite{Che14, AC14, Chen_2014, GS13, Wise_2016}. Explicitly, the underlying algebraic stack is 
\[
\underline{\mathscr{M}}_{g, \varsigma}(X, \beta)(\underline{S}) := \{ (f: C/S \xrightarrow{} X; \underline{\Sigma}) \mid g(C) = g, \mathbf{c}^{\underline{\Sigma}} = \varsigma, \underline{f}_* \underline{C} = \beta \}
\]
Let $\mathscr{M}_{g, \varsigma}^\circ(X, \beta) \subset \mathscr{M}_{g, \varsigma}(X, \beta)$ be the sub-stack where the log structure is trivial. Let $\mathfrak{M}_{g, \abs{\varsigma}}$ be the log stack parameterizing pre-stable curves with genus $g$ and $\abs{\varsigma}$ markings with the canonical log structure in \cite{doi:10.1142/S0129167X0000012X}. Denote $\Log_{\mathfrak{M}_{g, \abs{\varsigma}}}$ by $\mathfrak{M}_{g, \abs{\varsigma}}^{log}$ and $\Log_{\C_{triv}}$ by $\C^{log}$. We have the following diagram:
\[
\begin{tikzcd}
\mathscr{C}_{g, \varsigma}(X, \beta) \arrow[r] \arrow[d] \arrow[dr, phantom, "\lrcorner", very near start]
& \mathscr{M}_{g, \varsigma}(X, \beta) \arrow[d] 
& (f: C/S \xrightarrow{} X; \underline{\Sigma}) \arrow[d, maps to] \\
\mathfrak{C}_{g, \abs{\varsigma}}^{log} \arrow[r] \arrow[d] \arrow[dr, phantom, "\lrcorner", very near start]
& \mathfrak{M}_{g, \abs{\varsigma}}^{log} \arrow[d] \arrow[dd, bend left = 70]
& (C/S; \underline{\Sigma}) \arrow[d, maps to] \arrow[dd, maps to, bend left = 70] \\
\mathfrak{C}_{g, \abs{\varsigma}} \arrow[r]
& \mathfrak{M}_{g, \abs{\varsigma}}
& (C^{\sharp, \underline{\Sigma}}/S^\sharp; \underline{\Sigma}) \\
& \C^{log}
& S
\end{tikzcd}
\]
where the objects in the first column are the corresponding universal (log) curves and the arrows in the second column are forgetful morphisms described by the third column. Furthermore, the forgetful morphism $\mathfrak{M}_{g, \abs{\varsigma}}^{log} \xrightarrow{} \mathfrak{M}_{g, \abs{\varsigma}}$ is strict, hence induces an isomorphism $(\mathfrak{M}_{g, \abs{\varsigma}}^{log})^\circ \xrightarrow{\sim} \mathfrak{M}_{g, \abs{\varsigma}}^\circ$ of the open sub-stack parameterizing non-degenerate curves.

\paragraph{Deformation}
The \emph{$k^{th}$ evaluation map} is the natural transformation $\underline{\ev}_k: \underline{\mathscr{M}}_{g, \varsigma}(X, \beta) \xrightarrow{} \underline{X}$ defined by $(f: C/S; \underline{\Sigma}) \mapsto \underline{f} \circ \underline{\sigma}_k$. Let $P \subset \{ 1, \dots, \abs{\varsigma} \}$ and $\mathbf{x} := (x_k)_{k \in P}$ be a tuple of closed points in $X^\circ$. We define $\mathscr{M}_{g, \varsigma; P}(X, \beta; \mathbf{x})$ to be the sub-log-stack of $\mathscr{M}_{g, \varsigma}(X, \beta)$ (with the log structure induced by the closed embedding) defined by the following diagram.
\[
\begin{tikzcd}[row sep=3.5em, column sep=4.5em]
\underline{\mathscr{M}}_{g, \varsigma; P}(X, \beta; \mathbf{x}) \arrow[r] \arrow[d] \arrow[dr, phantom, "\lrcorner", very near start]
& \Pi_{k \in P} x_k \arrow[d] \\
\underline{\mathscr{M}}_{g, \varsigma}(X, \beta) \arrow[r, "\Pi_{k \in P} \ev_k"] 
& \Pi_{k \in P} \underline{X}
\end{tikzcd}
\]
If a stable log map over $S$ is contained in $\mathscr{M}_{g, \varsigma; P}(X, \beta; \mathbf{x})(\underline{S})$, i.e. $\underline{f}(\underline{\sigma}_k(\underline{S})) = \{ x_k \}$ for each $k \in P$, we say it \emph{satisfies point constraints $(P, \mathbf{x})$}. For a stable log map $(f: C/S \xrightarrow{} X; \underline{\Sigma})$ satisfying $(P, \mathbf{x})$, denote $f^* T_X(-\sum_{k \in P} \underline{\sigma}_k)$ (resp. $N_f(-\sum_{k \in P} \underline{\sigma}_k)$, $T_{C/S}(-\sum_{k \in P} \underline{\sigma}_k)$) by $f^* T_{X; P}$ (resp. $N_{f; P}$, $T_{C/S; P}$). It was proved in \cite{ACGS25} that its first order deformation and obstruction relative to the morphism $\mathscr{M}_{g, \varsigma; P}(X, \beta; \mathbf{x})(\underline{S}) \xrightarrow{} \mathfrak{M}_{g, \abs{\varsigma}}^{log}(\underline{S})$ (resp. $\mathscr{M}_{g, \varsigma; P}(X, \beta; \mathbf{x})(\underline{S}) \xrightarrow{} \C^{log}$) are given respectively by $\Hh^0(f^* T_{X; P})$ and $\Hh^1(f^* T_{X; P})$ (resp. $\Hh^0(N_{\overline{f}; P})$ and $\Hh^1(N_{\overline{f}; P})$)\footnote{Please be aware of that our notations are slightly different from \cite{CLT26}.}.

\subsection{Resolution of $A_n$ surface singularities}
\label{sec:A_n_sing}

Suppose $\underline{\pi}: \underline{\mathscr{C}} \xrightarrow{} \underline{T}$ is a proper family of curves over a smooth curve $\underline{T}$. We say a closed point $\overline{w} \in W$ is an \emph{$A_n$ surface singularity} ($n \geq 1$) if $\widehat{\OO}_{W, \overline{w}} \xrightarrow{\sim} \C[[x, y, t]] / (xy - t^{n+1})$ where $t$ is a local parameter of $\underline{T}$. By a standard computation (see e.g.~\cite[22.4.F]{vakil2025risingsea}), we can obtain a resolution of $\overline{w}$ by successive blow-ups along the singular points. Furthermore, a direct computation shows that the fiber of $\Van(t)$ is reduced, and the exceptional divisor has the following dual graph.
\[
\begin{dynkinDiagram}[edge length=1.25cm,
labels*={-2,-2,-2,-2}
]A{**.**}
\end{dynkinDiagram}
\]

\section{$\A^1$-curves in Logarithmic Context}
\label{sec:A^1_curves}

Following conventions in \cite{Chen_2015, Chen_2014, CZ19}, for a stable log map $(l: C/S \xrightarrow{} X; \underline{\Sigma})$, we call it an \emph{$\A^1$-map} if $\underline{l}$ is non-constant, $g(C) = 0$ and there is exactly one contact marking. We denote that contact marking by $\infty$ and the corresponding contact order by $\mathbf{c}^\infty$ unless otherwise stated. If an $\A^1$-map to $X$ is non-degenerate, we call it an \emph{$\A^1$-curve}. For simplicity, denote $\coprod_{\varsigma, \beta} \mathscr{M}_{0, \varsigma}(X, \beta)$ (resp. $\coprod_{\abs{\varsigma}} \mathfrak{M}_{0, \abs{\varsigma}}^{log}$) by $\mathscr{M}_{\A^1}(X)$ (resp. $\mathfrak{M}_{\A^1}^{log}$). Analogous to the case of rational curves, let $(l: C/S \xrightarrow{} X; \underline{\Sigma})$ be an $\A^1$-curve satisfying point constraints $(P, \mathbf{x})$. We say it is \emph{free} (resp. \emph{very free, $m$-free}) under point constraints $(P, \mathbf{x})$ if $\Hh^1(l^*T_{X; P}(-1))$ (resp. $\Hh^1(l^*T_{X; P}(-2))$, $\Hh^1(l^*T_{X; P}(-m-1))$) vanishes.

Recall that a \emph{classical $\A^1$-curve} is a non-constant proper morphism $\underline{l}^\circ: \A^1 \xrightarrow{} \underline{X}^\circ$. Letting $\underline{l}: \Pp^1 \xrightarrow{} \underline{X}$ be a morphism extending $\underline{l}^\circ$, it was proved in \cite{CZ19} that either $\underline{l}$ can be lifted to an $\A^1$-curve or $\underline{l}(\Pp^1) \subset \underline{X}^\circ$. Hence we can consider $\A^1$-curves as the generalization of the classical $\A^1$-curves in the logarithmic context.

In this section we give a brief discussion about the geometry of $\A^1$-curves. By \cite{CLT26}, the deformation theory of $\A^1$-curves presents many nice results when they intersect a codimension one stratum of the boundary. The deformations of a very free $\A^1$-curve dominant the stratum (\cref{sec:boundary_dom}). And we can glue two $\A^1$-curves when they coincide at the stratum, then obtain a one-parameter smoothing of the resulting $\A^1$-comb if the teeth are very free (\cref{sec:gluing}). Finally, we show that we can always reduce to this case by modifying $\underline{X}$ birationally in \cref{sec:concetrating}.


\subsection{Boundary dominance}
\label{sec:boundary_dom}
Let $(l: C/S \xrightarrow{} X; (\mathbf{p}, \infty))$ be an $\A^1$-map represented by $\vartheta \in \underline{\mathscr{M}}_{\A^1; P}(X; \mathbf{x})(\C)$. Suppose $x := \underline{l}(\infty) \in D_i^\circ$ for some $i$. Denote the evaluation map at the marking $\infty$ by $\underline{\ev}^\infty: \underline{\mathscr{M}}_{\A^1}(X) \xrightarrow{} \underline{D}$. According to \cite[Proposition 2.9]{CLT26} we have that the map
\[
\begin{tikzcd}
\der (\underline{\ev}^\infty) |_\vartheta: \Hh^0(N_{\overline{l}; P}) \arrow[r]
& \Hh^0(N_{\overline{l}; P} |_\infty) \arrow[r, "\sim"]
& T_{D_i} |_x
\end{tikzcd}
\]
is surjective if $\Hh^1(N_{\overline{l}; P}(-\infty))$ vanishes, where the canonical isomorphism $\Hh^0(N_{\overline{l}; P} |_\infty) \xrightarrow{\sim} T_{D_i} |_x$ is proved by \cite[Lemma 2.8]{CLT26}. Suppose $l$ is an $\A^1$-curve which is free under point constraints $(P, \mathbf{x})$. Since $\Hh^1(l^* T_{X; P}(-\infty)) = 0$ immediately implies that $\Hh^1(N_{\overline{l}; P}(-\infty)) = 0$, the deformation of $l$ related to $\mathscr{M}_{\A^1; P}(X,; \mathbf{x}) \xrightarrow{} \C^{log}$ dominates the $\underline{D}_i$.

\subsection{Gluing $\A^1$-curves}
\label{sec:gluing}
By slightly abusing notations, let $(l_j: C_j/\C_{triv} \xrightarrow{} X; (\mathbf{p}_j, \infty_j))$ be an $\A^1$-curve for $j = 1, 2$. Moreover, assume that $x := \underline{l}_1(\infty_1) = \underline{l}_2(\infty_2) \in \underline{D}_i^\circ$ for some $i$, i.e. the contact order $\mathbf{c^{\infty_j}}$ has exactly one non-zero component $c_j$ at the $i^{th}$ position. According to \cite[Section 2.6.2]{CLT26}, they can be glued to an \emph{$\A^1$-comb}\footnote{The term $\A^1$-comb is not used in any serious way in this article; for its formal definition, see \cite{Chen_2015}.} $(l: C/S \xrightarrow{} X; (\mathbf{p}, \infty))$ in the sense that $l |_{C_j} = l_j$. More explicitly, let $L$ be the log curve associated to the pair $(\Pp^1, \infty)$ with a marking $\infty$. The gluing is described as follows:
\begin{enumerate}[label=\textup{(\roman*)}]
\item The underlying curve is defined by $\underline{C} = \underline{C}_1 \cup_{\infty_1 = q_1} \underline{L} \cup_{\infty_2 = q_2} \underline{C}_2$ where $\{ q_1, q_2 \} \subset \Pp^1 \setminus \{ \infty \}$. The underlying morphism is defined by $\underline{l} |_{\underline{C}_j} = \underline{l}_j$ and $\underline{l}(\underline{L}) = \{ x \}$. The markings on $C$ are $(\mathbf{p} := (\mathbf{p}_1, \mathbf{p}_2), \infty)$;
\item The log point is defined by $S = (\N \cdot \log e \xrightarrow{} C[\N \cdot \log e])$. The log curve $(C/S; (\mathbf{p}, \infty))$ is defined by $C = C^{\sharp, (\mathbf{p}, \infty)} \times_{S^\sharp} S$, where $S \xrightarrow{} S^\sharp$ is determined by $\log e_j \mapsto d/c_{3-j} \cdot \log e$;
\item The log map $l$ is determined\footnote{Strictly speaking, here we are only describing a morphism $\overline{l}^\flat: \underline{l}^{-1} \overline{\cM}_X \xrightarrow{} \overline{\cM}_C$, but eventually this would determine $l^\flat: l^* \cM_X \xrightarrow{} \cM_C$, see \cite[Section 2.6.2]{CLT26}.} by the following formula, where $t$ is the a local parameter around the marking $\infty$, and $(t_j, s_j)$ are the local parameters around the around node $q_j$ corresponding to $L, C_j$ respectively, where $d := \operatorname{lcm}(c_1, c_2)$.
\[
\left\{
\begin{aligned}
\log D_i &\longmapsto d \cdot \log e &\text{ generically on $\underline{L}$} \\
\log D_i &\longmapsto d \cdot \log e + (c_1 + c_2) \cdot \log t &\text{ over }\infty \\
\log D_i &\longmapsto c_j \cdot \log s_j &\text{ over }q_j
\end{aligned}
\right.
\]
Notice that the construction of $l$ implies $\mathbf{c}^\infty = \mathbf{c}^{\infty_1} + \mathbf{c}^{\infty_2}$ immediately.
\end{enumerate}

If $l_j$ satisfies point constraints $(P_j, \mathbf{x}_j)$, then it is obvious that $l$ satisfies point constraints $(P := (P_1, P_2), \mathbf{x} := (\mathbf{x}_1, \mathbf{x}_2))$.

\begin{lemma}
\label{lem:deformation}
Let $\vartheta \in \underline{\mathscr{M}}_{\A^1; P}(X; \mathbf{x})(\C)$ be the closed point representing $(l: C/S \xrightarrow{} X; (\mathbf{p}, \infty))$. Denote $\mathscr{M} \subset \mathscr{M}_{\A^1; P}(X; \mathbf{x})$ and $\mathfrak{M} \subset \mathfrak{M}_{\A^1}^{log}$ be the connected components containing $\vartheta$\footnote{By abusing notations, the image of $\vartheta$ under any forgetful morphism is denoted by $\vartheta$ again.}. Define $\underline{\Ev}^\infty: \underline{\mathscr{M}} \xrightarrow{} \underline{\mathfrak{M}} \times \underline{D}_i$ to be the product of the forgetful morphism and $\underline{\ev}^\infty$. If $l_j$ is free under point constraints $(P_j, \mathbf{x}_j)$, then $\underline{\Ev}^\infty$ is smooth around $\vartheta$.
\end{lemma}

\begin{proof}
Let $n = \dim X$. Consider the natural exact sequence in $\Coh(\underline{C})$ coming from normalizing $\underline{C}$ and applying $- \otimes l^* T_{X; P}$:
\[
\begin{tikzcd}
0 \arrow[r]
& l^* T_{X; P} \arrow[r]
& (\oplus_{j = 1}^2 l_j^* T_{X; P_j}) \oplus \OO_{\underline{L}}^{\oplus n} \arrow[r, "\theta"]
& \oplus_{j = 1}^2 l_j^* T_{X; P_j} |_{\infty_j} \arrow[r]
& 0
\end{tikzcd}
\]
By applying $\Hh^0(-)$, we obtain the following long exact sequence. 
\[
\begin{tikzcd}
0 \arrow[r]
& \Hh^0(l^* T_{X; P}) \arrow[r]
& (\oplus_{j = 1}^2 \Hh^0(l_j^* T_{X; P_j})) \oplus \Hh^0(\OO_{\underline{L}})^{\oplus n} \arrow[r, "\Hh^0 \theta"]
& \oplus_{j = 1}^2 l_j^* T_{X; P_j} |_{\infty_j} \\ [-1.5em]
{} \arrow[r]
& \Hh^1(l^* T_{X; P}) \arrow[r]
& (\oplus_j \Hh^1(l_j^* T_{X; P_j})) \oplus \Hh^1(\OO_{\underline{L}})^{\oplus n} \arrow[r]
& 0
\end{tikzcd}
\]
Recall that $\underline{C}_j \xrightarrow{\sim} \underline{L} \xrightarrow{\sim} \Pp^1$, hence $\h^1(\OO_{\underline{L}}) = 0$ and freeness of $l_j$ implies $\h^1(l_j^* T_{X; P_j}) = 0$. Hence we have $\Hh^1(l^* T_{X; P}) \xrightarrow{\sim} \coker \Hh^0 \theta = 0$. Now consider the following exact sequences coming from evaluating global sections at $\infty$, where $M := \oplus_{j = 1}^2 \Hh^0(l_j^* T_{X; P_j})$ and $N := \oplus_{j = 1}^2 l_j^* T_{X; P_j} |_{\infty_j}$:
\[
\begin{tikzcd}
0 \arrow[r]
& \Hh^0(l^* T_{X; P}) \arrow[r] \arrow[d]
& M \oplus \Hh^0(\OO_{\underline{L}})^{\oplus n} \arrow[r, "\Hh^0 \theta"] \arrow[d] 
& N \arrow[r] \arrow[d] 
& 0 \\
0 \arrow[r]
& l^* T_{X; P} |_\infty \arrow[r]
& \OO_{\infty}^{\oplus n} \arrow[r]
& 0 \arrow[r]
& 0
\end{tikzcd}
\]
The freeness of $l_j$ implies that $\Hh^0 \theta(M) = N$, i.e. $M + \Hh^0(l^* T_{X; P}) = M \oplus \Hh^0(\OO_{\underline{L}})^{\oplus n}$. Notice that $M = \ker(M \oplus \Hh^0(\OO_{\underline{L}})^{\oplus n} \xrightarrow{} (\OO_{\underline{L}} |_\infty)^{\oplus n})$. Hence we have $\Hh^0(l^* T_{X; P}) \xrightarrow{} l^* T_{X; P} |_\infty \xrightarrow{\sim} T_{D_i} |_x$ is surjective. By standard arguments in deformation theory (see e.g. \cite[Proposition 2.3.6]{Sernesi2006Deformations}), the vanishing of $\Hh^1(l^* T_{X; P})$ and the surjectivity of $\Hh^0(l^* T_{X; P}) \to l^* T_{X; P} |_\infty$ imply $\underline{\Ev}^\infty$ is smooth around $\vartheta$.
\end{proof}

\begin{lemma}
\label{lem:log_smoothness}
There exists a neighborhood $\underline{U} \subset \underline{\mathfrak{M}}$ of $\vartheta$ with a smooth morphism $\underline{U} \xrightarrow{} \Spec \C[e]$ sending $\vartheta$ to $\Van(e)$.
\end{lemma}

\begin{proof}
By construction of $\mathfrak{M} \subset \mathfrak{M}_{\A^1}^{log}$, we have that $\overline{\cM}_{\mathfrak{M}, \vartheta} \xrightarrow{\sim} \overline{\cM}_S = \N \cdot \log e$. Hence there exists a neighborhood $U$ of $\vartheta$ with a chart $\N \cdot \log e \xrightarrow{} \cM_U$ which is a section of $\cM_{U, \vartheta} \xrightarrow{} \N \cdot \log e$ at the level of stalks at $\vartheta$ (see e.g. \cite[Appendix A, Proposition A.1.3 and Remark A.1.4]{Che14}). Since $\mathfrak{M}$ is log smooth (see e.g. (\cite[Theorem 3.11 and Remark 3.12]{ACGHS+13}) the canonical morphism $\underline{U} \xrightarrow{} \Spec \C[e]$ induced by the chart is smooth and sends $\vartheta$ to $V(e)$.
\end{proof}

\begin{theorem}
\label{thm:smoothing}
Suppose $l_j$ is $m_j$-free under point constraints $(P_j, \mathbf{x_j})$. The $\A^1$-comb $l$ obtained by gluing $l_1, l_2$ can be smoothed to an $\A^1$-curve which is $(m_1 + m_2)$-free under point constraints $(P, \mathbf{x})$. Explicitly, for any nonzero $\partial/\partial v \in T_{D_i} |_x$ there exist a log curve $B$ associated to pair $(\underline{B}, o)$ and an $\A^1$-map $(f: \mathscr{C}/B \xrightarrow{} X; (\mathbf{q}, \infty))$ satisfying the following conditions.
\begin{enumerate}[label=\textup{(\roman*)}]
\item The special fiber $(f|_o: \mathscr{C} |_o / o \xrightarrow{} X; (\mathbf{q}, \infty) |_o) = (l: C/S \xrightarrow{} X; (\mathbf{p}, \infty))$;
\item The generic fiber $(f|_{B^\circ}: \mathscr{C}|_{B^\circ} / B^\circ \xrightarrow{} X; (\mathbf{q}, \infty) |_{B^\circ})$ is a non-degenerate $\A^1$-map. In particular $\mathscr{C}^\circ = \mathscr{C} |_{B^\circ}$;
\item The tangent direction $(\underline{f} \circ \infty)_* (\partial/\partial e) = \partial/\partial v$, where $e$ is a local parameterizing system of $o$.
\item The open locus $\underline{\mathscr{C}} \setminus \{ q_1, q_2 \}$ is smooth and $\widehat{\OO}_{\mathscr{C}, q_j} \xrightarrow{\sim} \C[[s_j, t_j, b]] / (s_jt_j - b^{d/c_{3-j}})$ with the previously chosen local parameters $s_j, t_j$ at the node $q_j$ on $\mathscr{C} |_o$.
\end{enumerate}
Furthermore, a general fiber $(f |_b: \mathscr{C}|_b / b \to X; (\mathbf{q}, \infty) |_b)$ is a $(m + 1)$-free $\A^1$-curve under points constraint $(P, \mathbf{x})$.
\end{theorem}

\begin{proof}
Let $U \times V \subset \mathfrak{M} \times D_i$ be a sufficiently small neighborhood of $(\vartheta, x)$. By combining \cref{lem:log_smoothness} with the smoothness of $\underline{V}$, we see that there exists a smooth morphism $\underline{U} \times \underline{V} \xrightarrow{} \Spec \C[e]$ sending $(\vartheta, x)$ to $\Van(e)$ and $\partial/\partial v$ to $\partial/\partial e$. Let $\underline{B} \xrightarrow{} \Spec \C[e]$ be some neighborhood of $\Van(e)$ with a section $\underline{\phi}: \underline{B} \xrightarrow{} \underline{U} \times \underline{V}$. Since $\underline{\Ev}^\infty$ is smooth around $\vartheta$ by \cref{lem:deformation}, after possibly shrinking  $\underline{B}$, we can lift $\underline{\phi}$ to a morphism to $\underline{\mathscr{M}}$, which is sloppily denoted by $\underline{\phi}$ again.

Let $(f: \mathscr{C}/B \xrightarrow{} X; (\mathbf{q}, \infty))$ be the stable log map corresponding to $\underline{\phi}$, where $B$ is the log scheme defined by assigning log structure $\cM_B := \underline{\phi}^* \cM_{U \times V}$ on $\underline{B}$. Denote $\Van(e)$ by $o$. Notice that $B$ coincides with the log scheme associated to the pair $(\underline{B}, o)$. Since $\underline{\phi}^{-1}(\vartheta) = o$ and $\underline{\phi}^{-1}(U^\circ \times V) = B^\circ$ and $\underline{\phi}_* (\partial / \partial e) = \partial / \partial v$, conditions (i), (ii), (iii) are satisfied automatically. And (iv) is satisfied since the log morphism $B \xrightarrow{} B^\sharp$ is determined by $\log e_j \mapsto d/c_{3-j} \cdot \log e$ by the construction of $S \xrightarrow{} S^\sharp$.

After shrinking $B$ there is a collection of sections $\{ \underline{\eta}_k^j \}_{k = 1}^{m_j}$ intersecting $\underline{\mathscr{C}} |_o$ at $\underline{C}_j \setminus \{ q_j \}$ and a section $\eta$ intersecting $\underline{\mathscr{C}} |_o$ at $\underline{L} \setminus \{ q_1, q_2 \}$. By the long exact sequence of cohomology in the proof of \cref{lem:deformation}, we have $\h^1((f |_o)^* T_{X; P}(-\sum_{j = 1}^2 (\sum_{k = 1}^{m_j} \underline{\eta}_k^j)) - \eta) = 0$. By semi-continuity of $\h^1$ over $\underline{B}$, for a general fiber $\mathscr{C} |_b/b$ we have $\h^1((f |_b)^* T_{X; P}(- m_1 - m_2 - 1)) = 0$, i.e. $f |_b$ is $(m + 1)$-free.
\end{proof}

\subsection{Concentrating a contact order}
\label{sec:concetrating}
Since $X$ is defined by the strict normal crossing pair $(\underline{X}, \underline{D})$, there is a canonical exact sequence determining $T_X$:
\[
\begin{tikzcd}
0 \arrow[r]
& T_X \arrow[r]
& T_{\underline{X}} \arrow[r]
& \oplus_{i = 1}^r N_{D_i/X} \arrow[r]
& 0
\end{tikzcd}
\]
where $N_{D_i/X}$ is the proper push forward of the normal bundle related to $\underline{D}_i \subset \underline{X}$, and the morphism $T_{\underline{X}} \xrightarrow{} N_{D_i/X}$ is induced from the normal exact sequence. This can be obtained by dualizing the log cotangent sequence, see e.g. \cite[50.15]{stacks-project}.

Let $I$ run through the subsets of $\{ 1, \dots, r \}$. The collection of irreducible components of $\cap_{i \in I} \underline{D}_i$ is called the \emph{strata} of the pair $(\underline{X}, \underline{D})$. A \emph{toroidal blow-up} is the the blow-up $\underline{\rho}: \tilde{\underline{X}} \xrightarrow{} \underline{X}$ along some stratum $\underline{Z}$. We have that $\tilde{\underline{D}}$ is a strict normal crossing divisor and $\tilde{\underline{D}} = \underline{E} + \sum_{i = 1}^r \tilde{\underline{D}}_i$, where $\underline{E} := \underline{\rho}^{-1} \underline{Z}$ is the exceptional divisor. Let $\tilde{X}$ be the log scheme associated to the pair $(\tilde{\underline{X}}, \tilde{\underline{D}})$. Since $\{ \underline{\tilde{D}}_i\}_{i \in I}$ is a regular sequence on $\underline{E}$, we have $(\cap_{i \in I} \underline{\tilde{D}}_i) \cap \underline{E} = \emptyset$.

By constructing a global presentation of $\cM_{\tilde{X}}$ associated to $\tilde{D}_1, \dots, \tilde{D}_r, E$, we can lift $\underline{\rho}$ to a log morphism $\rho$ determined by the following formula.
\[
\left\{
\begin{aligned}
\underline{\rho}^* \underline{D}_i &= \underline{\tilde{D}}_i + \underline{E} &i \in I\\
\underline{\rho}^* \underline{D}_i &= \underline{\tilde{D}}_i &i \not\in I
\end{aligned}
\right.
\quad\Longrightarrow\quad
\left\{
\begin{aligned}
\log D_i &\longmapsto \log \tilde{D}_i + \log E &i \in I\\
\log D_i &\longmapsto \log \tilde{D}_i &i \not\in I
\end{aligned}
\right.
\]

\begin{lemma}
\label{lem:concentrate}
For a very free $\A^1$-curve $(l: C/\C_{triv} \xrightarrow{} X; \underline{\Sigma})$, let $Z$ be the stratum containing $\underline{l}(\infty)$ and $\rho: \tilde{X} \xrightarrow{} X$ be the corresponding toroidal blow-up. Let $\tilde{\underline{l}}$ be the strict transformation of $\underline{l}$. We have $\tilde{\underline{D}}_i \cdot \tilde{\underline{l}} = \max \{ (\underline{D}_i \cdot \underline{l} - \underline{E} \cdot \tilde{\underline{l}}), 0 \}$ and $\underline{E} \cdot \tilde{\underline{l}} = \min \{ \underline{D}_i \cdot \underline{l} \mid i \in I \}$.
\end{lemma}

\begin{proof}
The projection formula $\rho^* \underline{D}_i \cdot \underline{\tilde{l}} = \underline{D}_i \cdot \underline{l}$ immediately implies $\tilde{\underline{D}}_i = \max \{ (\underline{D}_i \cdot \underline{l} - \underline{E} \cdot \tilde{\underline{l}}, 0 \}$. Since $\underline{\tilde{D}}_i \cdot \underline{\tilde{l}} \geq 0$, we have $\underline{E} \cdot \tilde{\underline{l}} \leq \min \{ \underline{D}_i \cdot \underline{l} \mid i \in I \}$. Assume that $\underline{E} \cdot \tilde{\underline{l}} < \min \{ \underline{D}_i \cdot \underline{l} \mid i \in I \}$, then $\underline{\tilde{D}}_i \cdot \underline{\tilde{l}} > 0$ for each $i \in I$, which implies $\underline{\tilde{l}}(\infty) \in (\cap_{i \in I} \underline{\tilde{D}}_i) \cap \underline{E}$. This conflicts with the fact that $(\cap_{i \in I} \underline{\tilde{D}}_i) \cap \underline{E} = \emptyset$. In conclusion, we have $\underline{E} \cdot \tilde{\underline{l}} = \min \{ \underline{D}_i \cdot \underline{l} \mid i \in I \}$.
\end{proof}

Recall that $\rho$ is log \'etale, i.e. $\rho^* T_X \xrightarrow{\sim} T_{\tilde{X}}$ (see e.g. \cite[Section 6]{AST_2002__279__271_0}). By \cref{lem:concentrate}, we notice that when lifting $\underline{\tilde{l}}: \underline{C} \xrightarrow{} \underline{\tilde{X}}$ to a log map $(\tilde{l}: C/\C_{triv} \xrightarrow{} X; (\mathbf{p}, \infty))$ by $\log \tilde{D}_i \mapsto (\underline{\tilde{D}}_i \cdot \underline{\tilde{l}}) \cdot \log \infty$ and $\log E \mapsto (\underline{E} \cdot \underline{\tilde{l}}) \cdot \log \infty$, we have $\rho \circ \tilde{l} = l$ as log morphism and $\tilde{l}$ is $m$-free if $l$ is $m$-free under the same point constraints. Hence we obtain the following corollary.

\begin{corollary}
\label{col:reduction}
Suppose there is an $m$-free $\A^1$-curve $(l: C/\C_{triv} \xrightarrow{} X; (\mathbf{p}, \infty))$ under point constraints $(P, \mathbf{x})$. By replacing $X$ with a sequence of toroidal blow up along the stratum containing $\infty$ and replacing $l$ with its strict transformation if necessary, we can assume that $\underline{l}(\infty) \in \underline{D}_i^\circ$ for some $i$.
\end{corollary}

\section{Construction of an Analytically Dense Entire Curve}
\label{sec:construction}

Recall that the quasi-projective variety $\underline{X}^\circ$ is classically $\A^1$-connected if there exists a family of classical $\A^1$-curves $\underline{f}: \A^1 \times \underline{T} \xrightarrow{} \underline{X}^\circ$ which is doubly dominant. Our main result stated:
\mainthm*

With all the tools in hands, now we are ready to construct the dense entire curve in \cref{thm:main} without much efforts.

\subsection{Reduction}
Choose any compactification $\underline{X}^\circ \xrightarrow{} \underline{X}$ with a strict normal crossing boundary $\underline{D} = \cup_{i = 1}^r \underline{D}_i$ and let $X$ be the log scheme associated to pair $(\underline{X}, \underline{D})$. Let $\underline{g}: \Pp^1 \times \underline{T} \dashrightarrow \underline{X}$ be the rational map extending $\underline{f}$. By shrinking $T$, we can assume that $\underline{g}$ is a morphism and $T$ is integral. Denote the generic point of $T$ by $\eta$. By slightly abusing notations, we can lift $\underline{g}: \Pp^1 \times \underline{T} \xrightarrow{} \underline{X}$ to a log map $(g: \Pp_\infty^1 \times \underline{T} \xrightarrow{} X; (\infty))$ by $\log D_i \mapsto (\underline{D}_i \cdot \underline{g} |_\eta) \cdot \log \infty$ where $\Pp_\infty^1$ is the log scheme associated to the pair $(\Pp^1, \{ \infty \})$. Denote the contact order of $g$ along $\infty$ by $\mathbf{c}_g^\infty$, then either $\mathbf{c}_g^\infty = 0$ or $\mathbf{c}_g^\infty \neq 0$. We show that in both cases we can assume there exist a very free $\A^1$-curve intersecting exactly one boundary component $\Delta$ after modifying the compactification $X$.

\paragraph{Case 1: $\mathbf{c}_g^\infty = 0$}
Notice that $\underline{g}$ factors through $\underline{X}^\circ$, which implies there exist a very free rational curve $\underline{l}_0: \Pp^1 \xrightarrow{} \underline{X}^\circ$\footnote{This is a standard argument of very free rational curves, see for example \cite{debarre2001higher}.}. By pre-composing $\underline{l}_0$ with the degree $2$ covering $\Pp^1 \xrightarrow{} \Pp^1$ ramified at $\infty$, we assume that $\underline{l}_0$ is at least a $2$-free rational curve. Modify $X$ by blowing-up along $\underline{l}_0(\infty)$ and denote the exceptional divisor by $\Delta$, then replace $\underline{l}_0$ by its strict transformation and lift it to a log morphism by $\log \Delta \mapsto (\underline{\Delta} \cdot \underline{l}_0) \cdot \log \infty$. We have $(l_0: \Pp_\infty^1/\C_{triv} \xrightarrow{} X; (\infty))$ is a very free $\A^1$-curve intersecting $\Delta$ only.

\paragraph{Case 2: $\mathbf{c}_g^\infty \neq 0$}
Notice that $g$ is a doubly dominant $\A^1$-curve. By \cite[Proposition 2.7]{CZ19}, there is a very free $\A^1$-curve $(l_0: \Pp_\infty^1/\C_{triv} \xrightarrow{} X; (\infty))$. By \cref{col:reduction}, after modifying $X$ by a sequence of toroidal blow-ups at the stratum containing the image of $\infty$ and replacing $l_0$ by its strict transformation, we have that $\underline{l}_0(\infty) \in \underline{\Delta}^\circ$ for some boundary component $\Delta$.

\subsection{Construction}
In order to prove \cref{thm:main} via the analogous framework as in \cite[Section 5]{be7e579ff4b741e1af0f04cb0b13e272}, we need a finer control of the intersection of a curve and the boundary while the curve is deforming. This is the essential reason why logarithmic geometry is highly involved in the following proof.

\begin{proof}[Proof of \cref{thm:main}]
We divide the the proof into three steps.

\paragraph{Step 1} Embed $X$ into some projective space and equip $\underline{X}$ with the induced K\"ahler metric. Since $l_0$ is very free, by \cite[Proposition 2.7]{CZ19} the  deformations of $l_0$ dominate $X^\circ$ and $\Delta^\circ$ simultaneously, hence there exists an open subvariety $\underline{U}_0 \subset \underline{X}$ so that there is a very free $\A^1$-curve (as a deformation of $l_0$) through any closed point in $\underline{U}_0$. Let $\{ x_n \}_{n \in \N} \subset \underline{U}_0(\C) \cap \underline{X}^\circ (\C)$ be a countable set which is dense in $\underline{X}$ with respect to the metric. Let $l^n$ be a deformation of $l_0$ whose image contains $x_n$. Pick some closed point $p_n \in (l^n)^{-1}(x_n)$. By definition $l^n$ is very free if and only if $l^n$\footnote{Strictly speaking, we have modified the domain log curve of $l^n$ by adding a marking $p_n$.} is free under point constraint $p_n \mapsto x_n$. By \cref{sec:boundary_dom}, there is a a non-empty open subvariety $\underline{V}_n \in \underline{\Delta}$ contained in $\underline{\Ev}^\infty(\mathscr{M}_n)$, where $\mathscr{M}_n \subset \mathscr{M}_{\A^1}(X)$ is any irreducible component containing $l^n$.  

\paragraph{Step 2} We will construct a sequence of $\A^1$-curves $\{ (l_n: C_n/\C_{triv} \xrightarrow{} X; ((p_k^n)_{k = 1}^n, \infty)) \}_{n \in \N}$\footnote{Please be aware of that $-^n$ is simply a superscript, not the $n^{th}$ power.} which are very free under point constraints $p_k^n \mapsto x_k$ with $\underline{l}_n(\infty) \in \underline{V}_{n + 1}$ for each $n$ inductively. Denote the holomorphic map $(\underline{l} |_{\A^1})^{an}$ by $h_n$. Equip $\C$ with the usual metric and let $\overline{\mathbb{D}}_n \subset \C$ be the closed disk of radius $n$ centered at $0$. The sequence will satisfy that $\norm{h_{n + 1} - h_n}_{\overline{\mathbb{D}}_n} \leq 2^{-n}$ and $\abs{p_k^{n + 1} - p_k^n} \leq 2^{-n}$ for $k = 1, \dots, n$.

When $n = 1$, notice that by construction $\underline{V}_1 \cap \underline{V}_2 \neq \emptyset$, hence there exist some $\A^1$-curve $(l_1: C_1/\C_{triv} \xrightarrow{} X; (p_1^1 := p_1, \infty))$ which is free under point constraint $p_1^1 \mapsto x_1$ as a deformation of $f_1$ under point constraint $p_1 \mapsto x_1$

When $n = N + 1$, there is an $\A^1$-curve $(l_N: C_N/\C_{triv} \xrightarrow{} X; ((p_k^N)_{k = 1}^N, \infty))$ which is very free under point constraints $( \{ k \}_{k=1}^N, (x_k)_{k = 1}^N)$ by induction hypothesis. Since $\underline{l}_N(\infty) \in \underline{V}_{N + 1}$, there is a deformation of $l^{N+1}$, which is sloppily denoted by $l^{N+1}$ again, whose image contains $x_{N+1}$ and $l_N(\infty)$. Let $p_{N+1}^N$ be any closed point contained in $(\underline{l}^{N+1})^{-1}(x_{N+1})$. By definition, $l^{N+1}$ is free under point constraint $p_{N+1}^N \mapsto x_{N+1}$. As described in \cref{sec:gluing}, we can glue $l_N$ and $l^{N + 1}$ to an $\A^1$-comb $l$. By \cref{thm:smoothing}, there is a one-parameter smoothing $(f:\mathscr{C}/B \xrightarrow{} X; ((q_k)_{k = 1}^{N+1}, \infty))$ with the special fiber $f |_o = l$ and $q_k(\underline{B}) = x_k$. Recall that the generic fiber $\mathscr{C}^\circ / B^\circ$ is a $\Pp^1$-fibration. Thus $\mathscr{C}^\circ/B^\circ$ is a trivial $\Pp^1$-bundle after shrinking $B$ around $o$. Furthermore, since $(\underline{f} \circ \infty)_* T_B |_o$ can be any direction in $T_{\Delta} |_x$, we can assume that $(\underline{f} \circ \infty)^{-1} \underline{V}_{N + 2}$ is non-empty.

Let $\underline{\mathscr{C}}^\dagger$ be the minimal resolution of $\underline{\mathscr{C}}$. By the previous discussion in \cref{sec:A_n_sing}, the special fiber $\underline{\mathscr{C}}^\dagger |_o$ is reduced with the dual graph as follows, where $L$ is the component of $\mathscr{C} |_o$ containing the marking $\infty$, and $-^\dagger$ stands for strict transformation.
\[
\begin{dynkinDiagram}[edge length=1.25cm,
labels={\underline{C}_N^\dagger,,,\underline{L}^\dagger,,,(\underline{C}^{N+1})^\dagger},
labels*={,-2,-2,,-2,-2,}
]A{**.***.**}
\end{dynkinDiagram}
\]
Since any end curve of $\underline{\mathscr{C}}^\dagger |_o$ is a $(-1)$-curve, we can contract the components of $\underline{\mathscr{C}}^\dagger |_o$ from right to left (see e.g. \cite[Lemma 54.16.9]{stacks-project}) to obtain a morphism $\underline{\mathscr{C}}^\dagger \xrightarrow{} \Pp^1 \times \underline{B}^\dagger$. Equip $\Pp^1 \times \underline{B}^\dagger$ with the usual analytic coordinates. Up to isomorphism we can assume that $\infty(\underline{B}) = \{ \infty \} \times \underline{B}$.  Let $\underline{g}: \Pp^1 \times \underline{B} \dashrightarrow X$ be the rational map induced by $f$. By construction $(\underline{g}|_o)^{an} = (\underline{l}_N)^{an}$ with respect to the previously assigned coordinates on $\Pp^1 \times B$. Notice that by construction $\lim_{b \to o} (\underline{g} |_b)^{an} = (\underline{g} |_b)^{an} = h_{N+1}$. Hence we can choose a closed point $b \in B^\circ \cap (\underline{f} \circ \infty)^{-1} \underline{U}_{N + 2}$ which is analytically close enough to $o$ so that $\norm{(\underline{g} |_b)^{an} - h_N}_{\overline{\mathbb{D}}_N} \leq 2^{-N}$ and $\abs{q_k(b) - q_k(o)} \leq 2^{-N}$.  According to the constructions above, we are done by letting $(l_{N+1}: C_{N+1}/\C_{triv} \xrightarrow{} X; ((p_k^{N + 1})_{k = 1}^{N + 1}, \infty))$ be $(f|_b: \mathscr{C}|_b / b \xrightarrow{} X; ((q_k(b))_{k = 1}^{N + 1}, \infty))$.

\paragraph{Step 3} Notice that $h := \lim_{n \xrightarrow{} \infty} h_n$ exists by $\norm{h_{n+1} - h_n}_{\overline{\mathbb{D}}_n} \leq 2^{-n}$. Now it suffice to show that $h(\C)$ is contained in $\underline{X}^\circ$ and contains $\{ x_n \}_{n \in \N}$. By construction $h_n(p_k^n) = x_k$ and $p^k := \lim_{n \xrightarrow{} \infty} p_k^n$ exists, hence $h(p^k) = x_k$. Assume that $h(p) \in \underline{D}$ for some $p \in \C$. Let $Q$ be the polynomial that cuts out $\underline{D}$ at a Zariski neighborhood of $h(p)$. We have $(Q \circ h)(p) = 0$ and $(Q \circ h)(p^k) = Q(x_k) \neq 0$ for some $k$. By Hurwitz's Theorem (see e.g. \cite{ahlfors1979}) $Q \circ h_n$ must have some zero locus around $p$ when $n$ is sufficiently large, which conflicts with the fact that $l_n$ is an $\A^1$-curve. Hence we conclude that $h(\C)$ is contained in $\underline{X}^\circ$.
\end{proof}


\begin{Declaration_of_AI_use}
The author used ChatGPT Plus 5.6 sol for understanding the one parameter smoothing argument of a pre-stable curve, especially for ensuring the corresponding surface only has singularities of type $A_n$.
\end{Declaration_of_AI_use}

\begin{acknowledgements}
The author thanks Brian Lehmann for suggesting this project and discussing relative ideas, and Qile Chen for providing guidance in logarithmic geometry. The author also thanks Ariyan Javanpeykar for sharing the idea of this project.
\end{acknowledgements}

\bibliographystyle{amsalpha}
\bibliography{references}

\end{document}